\documentclass[11pt]{article}
\usepackage{hyperref} 
\usepackage[a4paper, margin = 2.2cm]{geometry}
\usepackage[english]{babel}
\usepackage{latexsym,amsmath,enumerate,graphics,enumerate,amsthm,tikz,hyperref,float,comment}
\usepackage{bbm}
\usepackage[mathscr]{euscript}
\usepackage[affil-it]{authblk}
\usepackage{enumerate,amsthm,dsfont,pstricks}
\usepackage{latexsym,amsmath,amssymb,amscd,wrapfig,graphicx}
\usepackage{wrapfig,graphicx,curves}
\usepackage{tikz}
\usetikzlibrary{hobby}
\usepackage{booktabs}
\usepackage{multirow}
\usepackage{siunitx}
\usepackage{hyperref}
\hypersetup{colorlinks=true, urlcolor=blue}

\newtheorem{theorem}{Theorem}[section]
\newtheorem{lemma}[theorem]{Lemma}
\newtheorem{proposition}[theorem]{Proposition}
\newtheorem{corollary}[theorem]{Corollary}

\newtheorem{conjecture}[theorem]{Conjecture}

\theoremstyle{definition}
\newtheorem{definition}[theorem]{Definition}

\newtheorem{remark}[theorem]{Remark}
\theoremstyle{remark}

\newcommand\ol{\overline}
\newcommand\relint{\operatorname{relint}}
\newcommand\closure{\operatorname{cl}}

\numberwithin{equation}{section}

\let\epsilon=\varepsilon

\makeatletter
\def\@maketitle{%
  \newpage
  \null
  \vskip 0em%
  \begin{center}%
  \let \footnote \thanks
    {\Large\bfseries \@title \par}%
    \vskip 0em%
    {\normalsize
      \lineskip 0em%
      \begin{tabular}[t]{c}%
        \@author
      \end{tabular}\par}%
    \vskip 0em%
    {\normalsize \@date}%
  \end{center}%
  \par
  \vskip 0em}
\makeatother

\begin{document}
\date{}
\title{\LARGE \sc  The Denjoy--Wolff Theorem for Hilbert Geometries}

\author[1]{Bas Lemmens%
\thanks{Email: \texttt{B.Lemmens@kent.ac.uk}}}
\affil[1]{School of Mathematics, Engineering and Physics,
University of Kent,\newline Canterbury CT2 7NX, UK}

\author[2]{Cormac Walsh%
\thanks{Email: \texttt{cormac.walsh@inria.fr}}}
\affil[2]{Inria and CMAP, Ecole Polytechnique, CNRS, 91128, Palaiseau, France}

\maketitle
\date{}

\begin{abstract}
Given a fixed-point-free nonexpansive mapping $f$ on a finite-dimensional
Hilbert metric space $D$, it is known that all accumulation points
of each orbit $\mathcal{O}(f;x)=\{f^n(x): n\geq 0\}$ lie inside $\partial D$.
In analogy to the classical Denjoy--Wolff theorem in complex dynamics,
it was conjectured by Karlsson and Nussbaum independently that there exists
a convex subset of $\partial D$ that contains all the accumulation points
of all orbits. In this note we present a proof of this conjecture,
which was discovered using AI tools. 
\end{abstract}

{\small {\bf Keywords:} Denjoy--Wolff theorem,
fixed-point-free nonexpansive maps,  Hilbert geometries}

{\small {\bf Subject Classification:} Primary 37D40; Secondary 47H09}

\section{Introduction}

The Denjoy--Wolff theorem concerns the long-term iterative behaviour of fixed-point-free holomorphic self-mappings of the open unit disc in $ \mathbb{C}$. It says that  every orbit of such a mapping converges to the same point in the boundary of the disc. The result was established by Denjoy \cite{De} and Wolff \cite{Wo1,Wo2} in the nineteen-twenties, and has motivated numerous extensions  to higher dimensional domains; see, for example, \cite{Ab,AR, Bu, BKR2,Chu, CR, He, He2, Mel, ReS1,Sta} and the references therein.  Holomorphic self-mappings of the disc are nonexpansive under the hyperbolic distance by  the Schwarz--Pick  lemma. This fact plays a key role in the proof of the Denjoy--Wolff theorem and has motivated the study of fixed-point-free nonexpansive mappings on metric spaces that possess features of nonpositive curvature. Investigations in this more general setting were  initiated by Beardon in \cite{Bea1,Bea2} and extended by Karlsson \cite{Ka}. 
Recall that a mapping $f\colon M\to M$ on a metric space $(M,\rho)$ is  
{\em nonexpansive} if 
\[
\rho \big(f(x),f(y) \big)\leq \rho(x,y)\mbox{\quad  for all $x,y$ in  $M$.}
\]

In this setting an important class is  formed by Hilbert metric spaces, which were introduced by Hilbert \cite{Hil}. They are Finsler metric spaces that naturally generalise Klein's model of real hyperbolic space. In some sense they are the real analogue of bounded convex domains in $\mathbb{C}^n$ with the Kobayashi or Carath\'eodory  distance. 
 
The Hilbert metric on a bounded open convex subset $D$ of a finite-dimensional vector space $V$ is defined as follows. Given distinct points $x,y\in D$ let  $x',y'\in\partial D$ be the points of intersection of the straight line through $x$ and $y$ and $\partial D$ such that $x$ is between $x'$ and $y$, and $y$ is between $y'$ and $x$. The {\em Hilbert  metric} is given by
\begin{equation}\label{eq:hil}
d(x,y) := \log\left(\frac{|x'-y|}{|x'-x|}\frac{|y'-x|}{|y'-y|}\right).
\end{equation}
We take $d(x,y) := 0$ when $x=y$.
The metric topology coincides with the vector space topology.

For finite-dimensional Hilbert metric spaces, Karlsson~\cite{Khb}
and Nussbaum~\cite{NTMNA} independently conjectured the following extension
of the Denjoy--Wolff theorem.

\begin{conjecture}[Karlsson--Nussbaum] \label{KN}
If $f\colon D\to D$ is a fixed-point-free nonexpansive mapping
on a finite-dimensional Hilbert metric space $(D,d)$,
then there exists a convex set $\Omega\subseteq \partial D$ such that
for each $x\in D$ all accumulation points of the orbit
$\mathcal{O}(f;x):=\{f^k(x) : k\geq 0\}$ lie in $\Omega$.  
\end{conjecture}

In fact, Nussbaum conjectured that the same assertion holds
in infinite dimensions under additional compactness conditions on $f$;
see \cite[Conjecture 4.21]{NTMNA}. 
Note that if $D$ is finite dimensional and its norm closure
is strictly convex, then each nonempty convex subset of $\partial D$ 
reduces to a single point. The conjecture was shown to hold in this case
by Beardon \cite{Bea2}, under the additional assumption that the map
is contractive.
In the general case, Karlsson and Noskov \cite{KN} established that the set
of accumulation points is contained in a star-shaped subset of the boundary.
The conjecture was confirmed for polytopes by Lins \cite{Li1}.
In addition, Lins constructed examples on the simplex that show that the set
of accumulation points need not be a singleton,
but could be a continuum in a boundary face.
Further supporting evidence was obtained in \cite{Hu,HW,LLNW,LiN,NTMNA}. 

\paragraph{AI statement} The main argument of this paper was produced by ChatGPT 6 Astra and 6.1 Sol in response to prompts from the second author concerning the Karlsson--Nussbaum conjecture. The arguments in the initial proof sketch were checked and corrected by the authors, who developed the details and substantially reorganised the exposition using established terminology and concepts. They also identified connections with the existing literature and checked the applicability of the cited results. The authors take full responsibility for the mathematical content and correctness of the paper.

\paragraph{Acknowledgement}
Cormac Walsh was partially funded by ANR-23-CE40-0012-03.

\section{Preliminaries} 
Throughout we will work with Birkhoff's version of the Hilbert metric; see, for example, \cite[Chapter 2]{LNBook}.  So, for a given bounded open convex set $D$ in a finite-dimensional  space $W$, we let $V := W \oplus \mathbb{R}$ and $\sigma \colon V \to \mathbb{R}$ be given by $\sigma(x, \lambda) := \lambda$. We consider the solid closed cone 
\[ C:= \big\{ \lambda (x,1) : \lambda \geq 0\mbox{ and }x \in \closure D\big\} \subset V, \]
which has a nonempty interior, denoted $\mathrm{int}\,C$. Thus, $D$ corresponds to  the cross-section $\Sigma:= \{ v \in \mathrm{int}\,C : \sigma(v) = 1 \}$.
The pair $(V,C)$ is a partially ordered vector space with an order unit.  Indeed, any element $v=(x,1)$ with $x\in D$ is an order unit. 
We will pick one and denote it by $u$. So, $(V,C,u)$ is a complete finite-dimensional order unit space with {\em order unit norm} 
\[
\|v\|_u =\inf\{\mu>0: -\mu u\leq v\leq \mu u\}.
\] 
The order $v\leq w $ means $w-v\in C$. 

For $v\in C$ and $w\in\mathrm{int}\,C$, put
\[
M(v/w) := \inf\{t\geq 0: v\leq tw\}.
\]
Using the {\em state space} 
\[
K :=\{\rho\in C^*: \rho(u)=1\}
\] 
and the Hahn--Banach theorem, we get the formula
\begin{equation} \label{var}
 M(v/w)=\max_{\rho\in K}\frac{\rho(v)}{\rho(w)}.
\end{equation}
Moreover, the $M$ function is continuous on $C\times\mathrm{int}\,C$.
The following result goes back to Birkhoff \cite{Bi}.

\begin{theorem}[Birkhoff]
For $x,y\in D$, let $v:=(x,1)$ and $w:=(y,1)$ be in $\Sigma$. Then 
\begin{equation*} 
 d(x,y)=\log M(v/w)+\log M(w/v).
\end{equation*}
\end{theorem}

Thus, the  Hilbert metric can be defined in terms of the ordering induced by the cone $C$. 

From now on we will view nonexpansive self-maps of $D$ as nonexpansive self-maps of $\Sigma\subset C$, and use the $M$ function to express the Hilbert distance on $\Sigma$. 

The key idea to establish the Karlsson--Nussbaum conjecture is to show that
for a fixed-point-free nonexpansive self-map $f$ of $(\Sigma, d)$
there exists a state $\alpha\in K$ such that $\alpha(f^n(x))\to 0$
for all $x\in \Sigma$. This implies that all accumulation points
of $\mathcal{O}(f;x)$ lie inside an exposed face of $\closure \Sigma$,
which is a convex subset of the boundary $\partial \Sigma$.
Here, the closure and boundary of $\Sigma$ are taken in its affine hull.
 
The following basic facts from convex analysis  will be useful.  For $w\in C$, let $F(w)$ denote the smallest face of $C$ containing $w$.

\begin{lemma} \label{convex}
Every face $F$ of $C$ is closed. Each $w\in C$ lies in $\relint F(w)$, and
\begin{equation*} 
F(w)= \big\{ z\in C: \text{$z\leq tw$ for some $t\ge0$} \big\}.
\end{equation*}
If $w\in\relint F$, there is $\mu>0$ such that
\begin{equation} \label{eq:uniform-face-domination}
 v\leq \mu w\qquad\mbox{ for all $v\in F\cap \closure\Sigma$.}
\end{equation}
Finally, for every nonempty $S\subset C\setminus\{0\}$, finitely many
points $p_1,\ldots,p_r\in S$ generate the smallest face containing $S$,
and $p_1+\cdots+p_r$ is in its relative interior.
\end{lemma}

It was shown by Beardon in \cite[Proposition 4.5]{Bea2} that
if the fixed-point-free nonexpansive map $f$ can be approximated pointwise
by a sequence of Lipschitz contractions, then one can use the unique
fixed points of these contractions to generate a horofunction $h$
such that $h(f(x))\leq h(x)$ for all $x$.
This result already implied that the statement holds
for strictly convex domains $D$; see \cite{Bea2}.
The proof presented here uses elements of this idea.
The difference is that we consider a larger family of strict contractions
coming from affine maps.  

For $y \in \Sigma$ and $z \in V$, and $\lambda>0$, define
\begin{equation*} 
 L_{y,\lambda}(z):=\frac{y+\lambda z}{1+\lambda}\mbox{\qquad and\qquad } 
 T_{y,\lambda}=L_{y,\lambda}\circ f.
\end{equation*}

\begin{lemma} \label{resolvent}
The map $L_{y,\lambda}\colon \Sigma\to \Sigma$ is a Lipschitz contraction in the Hilbert metric. Consequently, $T_{y,\lambda}$ has a unique fixed point, denoted
$v(y,\lambda)\in \Sigma$. It satisfies
\begin{equation}\label{eq:resolvent}
 w=v(y,\lambda)\quad\Longleftrightarrow\quad
 w=\frac{y+\lambda f(w)}{1+\lambda}.
\end{equation}
The map $(y,\lambda)\mapsto v(y,\lambda)$ is jointly continuous.
\end{lemma}

\begin{proof}
The positive linear map 
\[
 A_{y,\lambda}(w)=\frac{\sigma(w)y+\lambda w}{1+\lambda}
\]
on $C$  restricts to $L_{y,\lambda}$ on $\Sigma$.
The set $L_{y,\lambda}(\closure \Sigma)$ is a compact subset of $\Sigma$
and hence has finite $d$-diameter $\Delta_{y,\lambda}$.
Birkhoff's contraction theorem \cite{Bi} gives
\[
 \mathrm{Lip}_{d}(L_{y,\lambda})
 \leq\tanh(\Delta_{y,\lambda}/4)<1.
\]
Since $f$ is nonexpansive, $T_{y,\lambda}$ is also a Lipschitz contraction,
with the same upper bound on its Lipschitz constant.
The Hilbert metric is complete, so Banach's contraction theorem applies
to $T_{y,\lambda}$.

For continuity, suppose $(y_j,\lambda_j)\to(y,\lambda)$ with $y\in \Sigma$
and $\lambda>0$.
Let $\epsilon >0$ be such that $d(y_j,y)<\epsilon$ and 
$\lambda_j \leq \lambda +\epsilon$, for all $j\geq J$.
In particular, for $j\geq J$, we have $M(y/y_j)\leq e^\epsilon$,
and hence $ e^{-\epsilon}y\leq  y_j$.
So, for each $z\in \Sigma$ and $j\geq J$,
\[
L_{y_j,\lambda_j}(z)
    = \frac{y_j+\lambda_j z}{1+\lambda_j}
    \geq \frac{y_j}{1+\lambda_j}
    \geq \frac{e^{-\epsilon}y}{1+\lambda+\epsilon}
    = \kappa y,
\]
where $\kappa  = e^{-\epsilon}(1+\lambda+\epsilon)^{-1}$. The set $Y:= \{v\in \closure\Sigma: v\geq \kappa y\}$ is a closed subset of the compact set $\closure\Sigma$, and hence compact. Moreover, as $y\in \Sigma$, we have $Y\subset\Sigma$. 

Since $ L_{y_j,\lambda_j}(\Sigma)\subseteq Y$ for $j\geq J$,
we get that each $v(y_j,\lambda_j)\in Y$ for all $j\geq J$.
Consider a subsequence $(v(y_{j_k},\lambda_{j_k}))$ of $(v(y_j,\lambda_j))$
that converges to a limit $w\in\Sigma$.
As $Y$ is compact, we just need to show that $w = v(y,\lambda)$. 
Let $w_k:=  v(y_{j_k},\lambda_{j_k})$. Then 
\[
w = \lim_{k\to\infty} w_k
  = \lim_{k\to\infty} \frac{y_{j_k}+\lambda_{j_k} f(w_k)}{1+\lambda_{j_k}}
  = \frac{y+\lambda f(w)}{1+\lambda}.
\]
The uniqueness of the fixed point gives $w = v(y,\lambda)$.
\end{proof}

Note that the contraction constant may approach $1$ when $y$ approaches
$\partial \Sigma$. It turns out that the location of the accumulation points
of the sets of fixed points $v(x_n,\lambda)$ for a fixed $\lambda$
along $x_n:=f^n(x)$ is influenced by the escape rate of $f$;
see Theorem \ref{tau=0}.

The map $y\mapsto v(y,\lambda)$ has previously been used in
\cite[Section~3]{HW}.

\section{Horofunctions of Hilbert's metric } 
The horofunctions of the Hilbert metric were analysed by  Walsh in  \cite{Wa}, who showed that each horofunction has a Funk component and a reverse-Funk component. In the context of the proof here, a key role is played by the Funk component. 
Recall that on $\Sigma$ the \emph{Funk metric} is defined by 
\[
F(x,y) :=\log M(x/y),
\]
and the \emph{reverse-Funk metric} is given by
\[
RF(x,y) :=\log M(y/x) \mbox{\qquad (so $RF(x,y)=F(y,x)$)}.
\]
Using this notation, the Hilbert metric can be expressed as 
$d(x,y) =F(x,y)+RF(x,y)$ for $x,y\in \Sigma$.
The functions $F$ and $RF$ are not strictly speaking metrics on $\Sigma$
as they are not symmetric, but they satisfy the triangle inequality,
for example, $F(x,z)\leq F(x,y)+F(y,z)$.

Let $\rho$ be either $d$, $RF$, or $F$ on $\Sigma$.
Then, following Walsh \cite{Wa}, one constructs the respective
horocompactifications as follows.
Let $u\in \Sigma$ be the basepoint and consider the space $C(\Sigma)$
of continuous functions on $(\Sigma,d)$ equipped with the pointwise convergence
topology. Let $\mathrm{Lip}_u(\Sigma)$ be the set of $1$-Lipschitz functions
$g$ on $(\Sigma,d)$ with $g(u)=0$.
These functions form a closed subset of the product
\[
\prod_{x\in\Sigma} \big[{-}d(x,u),d(x,u) \big],
\]
since the Lipschitz inequalities and the normalization at $u$ are preserved under pointwise limits. Thus, Tychonov's compactness theorem implies that $\mathrm{Lip}_u(\Sigma)$ is compact. On $\mathrm{Lip}_u(\Sigma)$ the topology of compact convergence coincides with the topology of pointwise convergence.

Define $i_\rho\colon \Sigma\to C(\Sigma)$ by    
\begin{equation*} 
i_\rho(y)(x) := \rho(x,y)-\rho(u,y)\mbox{\qquad for $x\in \Sigma$}. 
\end{equation*}
It follows from the triangle inequality that $i_\rho(y)\in\mathrm{Lip}_u(\Sigma)$, so $i_\rho(\Sigma)$ has a compact closure in $C(\Sigma)$, which is denoted $\ol{\Sigma}^{\rho}$ and called the {\em horofunction compactification} of $(\Sigma,\rho)$. The {\em horofunction boundary} is the remainder $\partial\ol{\Sigma}^{\rho}:=\ol{\Sigma}^{\rho}\setminus i_\rho(\Sigma)$, and its elements are called {\em horofunctions}. Points of $i_\rho(\Sigma)$ are called {\em internal points}.
Since $(\Sigma,d)$ is separable, the pointwise convergence topology on the equi-Lipschitz family $\mathrm{Lip}_u(\Sigma)$ is metrisable. Consequently, $\ol{\Sigma}^{\rho}$ is compact metrisable, and each horofunction $h$ in $\ol{\Sigma}^{\rho}$ is the limit of a sequence
$(i_\rho(y_n))_n$ with $(y_n)_n$  in $\Sigma$. 

Note that we can extend $RF(x, y) := \log M(y / x)$ continuously to
$\Sigma \times \closure \Sigma$.
The next lemma is \cite[Theorem 1.3 and Lemma 4.5]{Wa}. 

\begin{lemma} \label{Walsh} 
Every horofunction $h$ in $\ol{\Sigma}^{d}$ has a unique decomposition
$h= r_{p}+\psi$ with $r_{p}\in \partial\ol{\Sigma}^{RF}$
and $\psi\in \partial\ol{\Sigma}^{F}$, where $p\in\partial \Sigma$, 
\[
r_p(z) := RF(z,p)-RF(u,p)\mbox{\qquad for $z\in\Sigma$},
\]
and $\psi$ is a Funk horofunction that is the limit of a sequence in $\Sigma$ converging to $p\in \partial \Sigma$. In particular, if $(y_n)$ is a sequence in $\Sigma$ such that $i_{d}(y_n)\to h = r_p+\psi$, then $y_n\to p\in\partial \Sigma$, $i_{RF}(y_n)\to r_p$ and $i_F(y_n)\to\psi$.
\end{lemma}

For the component convergence in the final assertion,
the continuity of $M$ gives, for each $z\in\Sigma$,
\[
i_{RF}(y_n)(z)=\log M(y_n/z)-\log M(y_n/u)\to\log M(p/z)-\log M(p/u)=r_p(z).
\]
Subtracting this from $i_d(y_n)\to h$ gives $i_F(y_n)\to\psi$.
This characterisation has the following consequence. 
\begin{corollary}\label{Walsh2} If $h_i=r_{p_i}+\psi_i\in\partial\ol{\Sigma}^{d}$ converges to $h=r_p+\psi\in\partial\ol{\Sigma}^{d}$, with the decompositions of Lemma \ref{Walsh}, then $p_i\to p$ in $\closure\Sigma$ and $\psi_i\to\psi$ in $\ol{\Sigma}^{F}$.
\end{corollary}
\begin{proof}
Let $\rho$ be a metric on $\ol{\Sigma}^{d}$ inducing the pointwise convergence topology. For each $i$, let $(y_{i,k})$ be a sequence in $\Sigma$ such that $i_{d}(y_{i,k})\to h_i$. By the previous lemma, $y_{i,k}\to  p_i$. Hence we can pick an index $k(i)$ such that 
\[
\rho(i_{d}(y_{i,k(i)}),h_i)<\frac{1}{i}\mbox{\qquad and \qquad} \|y_{i,k(i)}-p_i\|<\frac{1}{i}.
\]
As $h_i\to h$ we find that 
\[
\rho(i_{d}(y_{i,k(i)}),h)<\frac{1}{i} +\rho(h_i,h)\to 0.
\]
The previous lemma tells us that $y_{i,k(i)}\to p$, hence 
\[
\|p_i-p\|\leq \|p_i - y_{i,k(i)}\|+\|y_{i,k(i)} -p\|\to 0
\] 
and $r_{p_i}\to r_p$. Moreover,
\[
\psi_i = h_i-r_{p_i}\to h-r_p =\psi.
\qedhere
\]  
\end{proof}

It is useful to consider the exponential of $\psi \in \ol{\Sigma}^{F}$,  
\[
b_\psi:= e^\psi.
\] 

\begin{lemma} \label{bpsi}
For $ \psi \in \ol{\Sigma}^{F}$, the function $b_\psi$ satisfies:
\begin{enumerate}[(i)]
\item \label{itm:unique}
$b_\psi$ has a unique continuous extension to $\closure\Sigma$;
\item \label{itm:lipschitz}
These extensions are 1-Lipschitz with respect to the order unit norm on $V$;
\item \label{itm:uniform}
If $\psi_j\to \psi$ in  $\ol{\Sigma}^{F}$, then $b_{\psi_j}\to b_\psi$ uniformly on $\closure\Sigma$. In particular, if $p_j\in\closure\Sigma$ and $p_j\to p\in\closure\Sigma$, then $b_{\psi_j}(p_j)\to b_\psi(p)$;
\item \label{itm:homogeneous}
$b_\psi$ has a homogeneous extension to $C$ that is convex, continuous,
and order preserving;
\item \label{itm:state}
There exists a state $\alpha \in K$ such that $b_\psi(x) \geq \alpha(x)$
for all $x\in  \closure\Sigma$.
\end{enumerate}
\end{lemma}

\begin{proof}
Let $v\in \Sigma$ and note that for $y\in \closure\Sigma$  we can define 
\[
b_{i_{F}(v)}(y)  := \frac{M(y/v)}{M(u/v)}.
\]
This extension is 1-Lipschitz with respect to the order unit norm on $V$.
Indeed, let $y,z\in \closure\Sigma$ be distinct
and set $\mu :=\|y-z\|_u>0$. Then $-\mu u\leq y-z\leq \mu u$, so  
\[
z\leq y +\mu u \qquad \mbox{and} \qquad y\leq z+\mu u.
\]
It follows that 
\[
b_{i_{F}(v)}(y)
    = \frac{M(y/v)}{M(u/v)}
    \leq \frac{M \big( (z+\mu u)/v \big)} {M(u/v)}
    \leq  \frac{M(z/v)+\mu M(u/v)}{M(u/v)}
    = b_{i_{F}(v)}(z) +\mu,
\]
and hence
\[
b_{i_{F}(v)}(y) -b_{i_{F}(v)}(z)  \leq \mu = \|y-z\|_u.
\]
Interchanging the roles of $y$ and $z$
shows that $b_{i_{F}(v)}$ is a $1$-Lipschitz function  on $\closure\Sigma$ with respect to the order unit norm for each $v\in \Sigma$.

For each horofunction $\psi \in \partial \ol{\Sigma}^{F}$,
the map $b_\psi$ is the pointwise limit on $\Sigma$ of functions
of the form $b_{i_{F}(v)}$. It is thus $1$-Lipschitz on $\Sigma$,
and hence extends uniquely and continuously to a $1$-Lipschitz function
on $\closure \Sigma$.
This establishes (\ref{itm:unique}) and (\ref{itm:lipschitz}).
To show (\ref{itm:uniform}), it is enough to note that the
$1$-Lipschitz functions are equicontinuous,
and so pointwise convergence on $\Sigma$ is 
equivalent to uniform convergence on $\closure \Sigma$;
see~\cite[Chapter X, \S2.4, Thm.1/Cor.1]{BourbakiGT2}.

To prove (\ref{itm:homogeneous}),
let $\psi \in \ol{\Sigma}^{F}$ and define
\[
\bar{b}_\psi(y)  := \sigma(y)b_\psi(\sigma(y)^{-1}y)
\qquad \text{for $y\in C\setminus\{0\}$},
\]
and $\bar{b}_\psi(0) := 0$.
This is the unique homogeneous extension to $C$. Choose $v_j\in\Sigma$ such that $\psi_j:=i_F(v_j)\to\psi$. For these internal points we have
\[
\bar{b}_{\psi_j}(y) = M(y/v_j)M(u/v_j)^{-1}.
\]
These functions are homogeneous, order preserving, and continuous on $C$.
They are also convex, since, for $a,c\in C$ and $t\in[0,1]$,
\[
M \big((ta+(1-t)c)/v_j \big) \leq tM(a/v_j)+(1-t)M(c/v_j).
\]
Moreover, each $\bar b_{\psi_j}$ is 1-Lipschitz with respect to the order unit norm on $C$, by the argument in the first paragraph of the proof. By homogeneity we get for $y\in C$ that
\[
|\bar{b}_{\psi_j}(y)-\bar{b}_\psi(y)|
\leq \sigma(y)\,
\|b_{\psi_j}-b_\psi\|_{\infty,\closure\Sigma}.
\]
Consequently, $\bar b_{\psi_j}\to\bar b_\psi$ uniformly on every compact subset of $C$. Homogeneity, convexity, and order preservation pass to the limit. As $|\bar b_{\psi_j}(x)-\bar b_{\psi_j}(y)|\leq\|x-y\|_u$ for $x,y\in C$, the same inequality holds for $\bar b_\psi$, proving continuity. Moreover, $0\leq\bar b_\psi(y)\leq\|y\|_u$ for all $y\in C$.

Finally, we use the argument of \cite[Lemma 5.4]{LLNW} to prove
(\ref{itm:state}) directly.
For each $j$, choose $\alpha_j\in K$ attaining the maximum in (\ref{var})
so that
\[
M(u/v_j)=\frac{1}{\alpha_j(v_j)}.
\]
Then, for every $z\in C$,
\[
\alpha_j(z)\leq\frac{M(z/v_j)}{M(u/v_j)}=\bar b_{\psi_j}(z).
\]
By compactness of $K$, we may pass to a subsequence such that
$\alpha_j\to\alpha\in K$. Taking limits gives $\alpha(z)\leq\bar b_\psi(z)$
for every $z\in C$, proving (\ref{itm:state}).
\end{proof}

From now on we also write $b_\psi$ for its homogeneous extension to $C$.

\begin{corollary} \label{cor1}
If $v_n\to p\in\partial \Sigma$ gives a horofunction
$h\in \partial \ol{\Sigma}^{d}$ with decomposition $h= r_{p}+\psi$,
 where $r_{p}\in \partial\ol{\Sigma}^{RF}$ and
$\psi\in \partial\ol{\Sigma}^{F}$, then 
\begin{equation} \label{b1}
M(p/z)b_\psi(z) = M(p/u)e^{h(z)}\mbox{\qquad for all }z\in \Sigma
\end{equation}
and 
\begin{equation*} 
b_\psi(p)=0.
\end{equation*}
\end{corollary}

\begin{proof}
Equation (\ref{b1}) follows directly from Lemma \ref{Walsh}. For the defining sequence $(v_n)$, Lemma \ref{Walsh} gives $i_F(v_n)\to\psi$. Choose $\rho\in K$ with $\rho(p)=0$. Then (\ref{var}) gives $M(u/v_n)\geq1/\rho(v_n)\to\infty$. Lemma \ref{bpsi}(iii), applied at $v_n\to p$, now yields
\[
b_\psi(p)=\lim_n b_{i_F(v_n)}(v_n)=\lim_n M(u/v_n)^{-1}=0.
\qedhere
\]
\end{proof}

\section{Escape rate} 
The following fact is well known.
It follows by combining Ca{\l}ka's theorem \cite{Ca} with the fact that
a bounded Hilbert orbit yields a fixed point; see \cite[Corollary 3.16]{NTMNA}.

\begin{lemma}
If $f$ is a fixed-point-free nonexpansive mapping on $(\Sigma, d)$,
then for each $x\in \Sigma$ all accumulation points of $\mathcal{O}(f;x)$
are contained in $\partial \Sigma$, and $\lim_n d(f^n(x),x) =\infty$.  
\end{lemma}

For $n\in \mathbb{N}$ and $x\in\Sigma$, define $s_n(x):=d(f^n(x),x)$.
Then $(s_n(x))$ is subadditive. Hence  the {\em escape rate} of $f$, 
\[
\tau := \lim_n \frac{s_n(x)}{n} = \inf_{n\ge 1} \frac{s_n(x)}{n},
\]
exists and is independent of $x\in\Sigma$, by the nonexpansiveness of $f$. 

The case $\tau>0$ was settled by Karlsson \cite{Khb}. 

\begin{theorem}[Karlsson]\label{Karlsson}
If $f$ is a fixed-point-free nonexpansive mapping on $(\Sigma, d)$
with $\tau>0$, then Conjecture \ref{KN} holds. 
\end{theorem}

However, there are instances where $\tau=0$.
An interesting example of such a mapping is a parabolic isometry of the disc;
see, for instance, \cite[Example 6.2]{LLNW}.
The proof presented here focuses on the case where $\tau=0$
and uses the following fact. 

\begin{lemma}\label{bto0}
If there exist a Funk horofunction $\psi$ and an $x\in\Sigma$ with $b_\psi(f^n(x))\to 0$, then Conjecture \ref{KN} holds. 
\end{lemma}

\begin{proof}
From Lemma \ref{bpsi} we know there exists a state $\alpha\in K$
such that $\alpha(z) \leq b_\psi(z)$ for all $z\in\closure\Sigma$.
For $y\in \Sigma$, we get from the nonexpansiveness of $f$ that  
\[
M \big( f^n(y)/f^n(x) \big) \leq e^{d(f^n(y),f^n(x))} \leq e^{d(x,y)}.
\]
It follows that
\[
\alpha \big(f^n(y) \big)
    \leq e^{d(x,y)} \alpha \big(f^n(x) \big)
    \leq e^{d(x,y)}b_\psi \big(f^n(x) \big)
    \to 0.
\]
This implies that for each $y\in \Sigma$ all accumulation points of the orbit  lie in the boundary face $\{w\in\closure \Sigma: \alpha(w) =0\}$ of $\closure\Sigma$. 
\end{proof}

For the remainder of the paper we assume that $f$ is
a fixed-point-free nonexpansive mapping on $(\Sigma,d)$
and write $x_n:=f^n(x)$ for $n\geq 0$.  
The following result links the escape rate to the location
of the fixed points $v(x_n,\lambda)$ from Lemma \ref{resolvent}. 

\begin{theorem} \label{tau=0}
Let $\lambda>0$ be fixed. If $x_{n_j}\to p\in\partial \Sigma$
and the fixed points
$v(x_{n_j},\lambda)\to v\in\Sigma$,
then $\tau >0$.
\end{theorem}

\begin{proof}
Set $w:=f(v)$, so
\begin{equation} \label{w}
w = \Big( 1 + \frac{1} {\lambda} \Big) v -\frac {1} {\lambda} p.
\end{equation}

Using the compactness of $\ol{\Sigma}^{d}$ and applying a diagonal argument,
we may assume after taking subsequences that $i_{d}(x_{n_j+k})$ converges to
a horofunction $h_k := r_{p_k} +\psi_k$ in $\partial\ol{\Sigma}^{d}$
for all $k\geq 0$. So, $r_{p_k}\in\partial \ol{\Sigma}^{RF}$,
with $x_{n_j+k}\to p_k\in\partial \Sigma$,
and $\psi_k\in \partial \ol{\Sigma}^{F}$ for all $k$.
We will write $b_k := b_{\psi_k}$ for all $k\geq 0$. 

For each $k\geq 0$, we have that 
\begin{equation}\label{s_k}
d(x_{n_j+k},x_{n_j})\leq s_k(x)
\qquad \text{for all j}.
\end{equation} 
Taking limits we find that 
\[
e^{-s_k(x)}p\leq p_k\leq e^{s_k(x)}p.
\]
Lemma \ref{convex} implies that $F(p_k) = F(p)$.
Moreover, Corollary \ref{cor1} gives $b_k(p_k)=0$ for all $k$, and so
\begin{equation}\label{b_k(p)=0}
b_k(p) =0 \mbox{\qquad for all }k\geq 0,
\end{equation}  
as $b_k$ is order-preserving on $C$ by Lemma \ref{bpsi}.

For each fixed $k\geq0$, set $a_{j,k}:=d(x_{n_j+k},u)-d(x_{n_j},u)$. The triangle inequality and (\ref{s_k}) give
\[
|a_{j,k}|\leq d(x_{n_j+k},x_{n_j})\leq s_k(x).
\]
A further diagonal argument allows us to pass to a subsequence such that
\[
\alpha_k:=\lim_j a_{j,k}
\]
exists for every $k\geq0$.
Define $r_n(x):=d(x_n,u)$ and
\begin{equation*} \label{H_k}
H_k(z) := h_k(z) + \alpha_k = \lim_j \big( d(z,x_{n_j+k}) -r_{n_j}(x) \big).
\end{equation*}
Nonexpansiveness gives 
\begin{equation} \label{H_kleq}
H_{k+1} \big(f(z) \big) \leq H_k(z)
\qquad\mbox{for all $z\in\Sigma$ and $k\geq 0$}.
\end{equation}
As $|\alpha_k|\leq s_k(x)$ and $h_k$ is 1-Lipschitz
and takes the value $0$ at $u$, we have
\begin{equation}\label{H_k2}
-d(u,z) -s_k(x)\leq H_k(z)\leq d(u,z)+s_k(x)
\mbox{\qquad for all $z\in\Sigma$ and $k\geq 0$.}
\end{equation}

Since $p\in\relint F(p)$ there exists a $\delta\geq 1$
such that $z\leq \delta p$ for all $z\in F(p)\cap \closure \Sigma$.
In particular, 
\begin{equation} \label{delta}
\delta^{-1}p_k\leq p\mbox{\qquad for all }k\geq 0.
\end{equation}

From (\ref{w}) we have
$w\leq(1+\lambda^{-1})v=w+\lambda^{-1}p$.
The convexity and homogeneity of $b_k$ imply its subadditivity.
Together with order preservation and (\ref{b_k(p)=0}), this gives
\[
b_k(w)
    \leq \Big( 1 + \frac {1} {\lambda} \Big) b_k(v)
    \leq b_k(w) + \frac {1} {\lambda} b_k(p)
    = b_k(w),
\]
and hence
\begin{equation}\label{bkw}
b_k(w) = \Big( 1 + \frac {1} {\lambda} \Big) b_k(v)
\qquad \mbox{for all $k\geq 0$}.
\end{equation}

There exists a state $\beta_k\in K$ such that
$M(p_k/v) = \beta_k(p_k) / \beta_k(v) \geq 1$.
It now follows from (\ref{w}) and (\ref{delta}) that 
\[
\beta_k(w)  = \Big(1+\frac{1}{\lambda}\Big)\beta_k(v)-\Big(\frac{1}{\lambda}\Big)\beta_k(p)\leq \Big(1+\frac{1}{\lambda}\Big)\beta_k(v) -\Big(\frac{1}{\delta\lambda}\Big)\beta_k(p_k)\leq \Big(1+\frac{1}{\lambda}-\frac{1}{\delta\lambda}\Big)\beta_k(v).
\]
This implies that 
\begin{equation*} 
M(p_k/w) = \max_{\alpha\in K} \frac {\alpha(p_k)} {\alpha(w)}
    \geq \frac {\beta_k(p_k)} {\beta_k(w)}
    \geq \Big( 1+\frac {1} {\lambda} -\frac {1} {\delta\lambda} \Big)^{-1}M(p_k/v)\mbox{\qquad for all }k\geq 0.
\end{equation*}
Combining this with (\ref{bkw}) we deduce that 
\begin{align*}
H_k(w)-H_k(v) & = h_k(w)-h_k(v) \\
  &= \log M(p_k/w)-\log M(p_k/v) + \psi_k(w) -\psi_k(v)\\
  &\geq \log \Big(1+\frac{1}{\lambda}-\frac{1}{\delta\lambda}\Big)^{-1}+\log b_k(w)-\log b_k(v)\\
  &\geq  \log \Big(\Big(1+\frac{1}{\lambda}\Big)\Big(1+\frac{1}{\lambda}-\frac{1}{\delta\lambda}\Big)^{-1}\Big)=:\gamma>0,
\end{align*}
for all $k\geq 0$. Note that $\gamma$ is independent of $k$.

Applying this inequality with index $k+1$ at $w=f(v)$ and using (\ref{H_kleq})
gives 
\[
H_{k+1}(v) + \gamma \leq H_{k+1} \big( f(v) \big) \leq H_k(v).
\]
By induction, $H_k(v)\leq H_0(v) - k \gamma$.
Together with (\ref{H_k2}) this yields
\[
s_k(x)\geq k\gamma -H_0(v)-d(u,v),
\]
which shows that $\tau =\lim_k s_k(x)/k \geq \gamma>0$.
This completes the proof.
\end{proof}

\section{A connected family of nonincreasing horofunctions}

For $m\geq 1$, let $\mathcal{H}_m$ be the closure of
$\big\{i_{d}(v(y,\lambda)) :
\text{$y\in \Sigma$ and $\lambda\geq m$} \big\}$
in $ \ol{\Sigma}^{d}$, and set 
\[
\mathcal{H}=\bigcap_{m\geq 1}\mathcal{H}_m.
\]
We will show next that each $h\in \mathcal{H}$ is a Hilbert metric horofunction
whose value decreases along iterates of $f$. A similar argument was used
by Beardon \cite{Bea2} in the case where $y\in\Sigma$ is fixed.
The main novelty here is that we allow $y$ and $\lambda$ to vary simultaneously
and consider all possible limits.
It will turn out to be important that the set of limits is connected.

\begin{proposition} \label{connected}
The set $\mathcal{H}$ is nonempty, compact, and connected.
Moreover, each $h\in \mathcal{H}$ is a Hilbert metric horofunction
satisfying $h(f(z))\leq h(z)$ for all $z\in\Sigma$.
\end{proposition}

\begin{proof}
For each $m\geq1$, the set $\mathcal H_m$ is nonempty and compact. The space $\Sigma\times[m,\infty)$ is connected, and for each $z\in\Sigma$ the map $(y,\lambda)\mapsto d(z,v(y,\lambda))-d(u,v(y,\lambda))$ is continuous.
Hence $(y,\lambda)\mapsto i_d(v(y,\lambda))$ is continuous and has a connected
image, and so the closure $\mathcal H_m$ of the image is connected.
Since the nonempty compact connected sets $\mathcal H_m$ are nested,
their intersection $\mathcal H$ is nonempty, compact, and connected.

It remains to show that $h\in\mathcal{H}$ is a horofunction.
As $\ol{\Sigma}^{d}$ is metrisable, we can choose a metric $\rho$ on it
compatible with its topology.
For each $j \ge 1$, we have $h \in \mathcal{H}_j$, and so
we can choose $\lambda_j\ge j$ and $y_j\in \Sigma$ with
\[
\rho \big( i_{d}(v_j),h \big) < \frac {1} {j},
\]
where $v_j:=v(y_j,\lambda_j)$. It follows that $\lambda_j\to\infty$
and $i_{d}(v_j)\to h$ in $\ol{\Sigma}^{d}$. 

Since $v_j$ and $y_j$ are in $\Sigma$, a bounded set,
(\ref{eq:resolvent}) gives, in the vector-space topology,
\[
f(v_j)-v_j = \frac {1} {\lambda_j} (v_j-y_j)\to 0.
\]
If $h$ were an interior point of $\ol{\Sigma}^{d}$, then $v_j$ would converge
to a point $v\in \Sigma$, which would imply that $f(v)=v$.
Since we have assumed that $f$ has no fixed points,
we conclude that $h$ is a horofunction.
Lemma \ref{Walsh} then gives $v_j\to p\in\partial\Sigma$.

Finally, we apply Beardon's approximation argument with $T_j=L_{y_j,\lambda_j}\circ f$. These maps are nonexpansive and fix $v_j$.
Because $(y_j)$ is bounded in $V$, for each fixed $z\in\Sigma$ we have,
in the vector-space topology,
\[
 T_j(z)=\frac{y_j+\lambda_j f(z)}{1+\lambda_j}\to f(z),
\qquad \text{as $j\to\infty$}.
 \]
Since $f(z)\in\Sigma$ and the Hilbert and vector-space topologies
agree on $\Sigma$, it follows that $d(f(z),T_j(z))$ converges to zero. As
\begin{align*}
d \big( f(z),v_j \big)-d(u,v_j)
    &\leq  d \big(f(z),T_j(z) \big)+ d \big(T_j(z),T_j(v_j) \big) -d(u,v_j) \\
    &\leq d \big(f(z),T_j(z) \big)+ d(z,v_j) -d(u,v_j),
\end{align*}
we deduce after taking limits as $j\to\infty$  that $h(f(z))\leq h(z)$. 
\end{proof}

The following lemma gives a sufficient condition to prove Conjecture \ref{KN}.

\begin{lemma} \label{Vanish1}
If there exist an $h= r_p+\psi$ in $\mathcal{H}$ and an $x\in\Sigma$
with $h(f^{n_i}(x))\to-\infty$, then Conjecture \ref{KN} holds.
Equivalently, it suffices to show that 
\[
M \big(p/f^{n_i}(x) \big) \, b_\psi \big(f^{n_i}(x) \big) \to 0.
\]
\end{lemma}

\begin{proof}
By the previous proposition, $h(f^n(x))$ is nonincreasing,
and so $h(f^n(x))\to-\infty$.
Identity (\ref{b1}) and the fact that $M(\cdot / \cdot)\geq 1$
on $\closure \Sigma \times \Sigma$ give $b_\psi(f^{n_i}(x))\to 0$.
The conclusion follows from Lemma \ref{bto0}.
\end{proof}
 
We next relate accumulation points of the orbit to elements of $\mathcal{H}$,
when the escape rate is zero.

\begin{lemma} \label{lem:inactive}
Suppose $\tau=0$. Then for every accumulation point $q\in\partial \Sigma$
of $(x_n)$, there is $h=r_p+\psi\in\mathcal{H}$ such that $b_\psi(q)=0$.
\end{lemma}

\begin{proof}
Choose $x_{n_i}\to q$ and fix an integer $j\geq 1$.
As $\tau=0$, Theorem \ref{tau=0} rules out accumulation points
of $v(x_{n_i},j)$ in $\Sigma$.
Since $\{y \in \Sigma : M(u / y) \le R\}$ is compact for every $R > 0$,
we deduce that
\[
M \big( u / v(x_{n_i},j) \big) \to \infty
\qquad \mbox{as $i\to\infty$}.
\]
Choose increasing indices $i(j)$ such that
$ v_j:=v(x_{n_{i(j)}},j)$ satisfies 
\[
M(u/v_j)\ge j^2.
\]
Equation (\ref{eq:resolvent}) gives $x_{n_{i(j)}}\leq (1+j)v_j$.
Hence,
\[
b_{i_F(v_j)} \big(x_{n_{i(j)}} \big)
    = \frac {M \big(x_{n_{i(j)}}/v_j \big)} {M(u/v_j)}
    \le \frac{1+j}{j^2}\to 0.
\]

We can pass to a subsequence so that $i_d(v_j)$ converges to a horofunction
$h\in\mathcal H$, where $h=r_p+\psi$.
By Lemma \ref{Walsh}, $i_F(v_j)\to\psi$. Since $x_{n_{i(j)}}\to q$, Lemma \ref{bpsi}(iii) and the preceding estimate give
\[
b_\psi(q) = \lim_j b_{i_F(v_j)} \big(x_{n_{i(j)}} \big) = 0.
\qedhere
\]
\end{proof}

\section{Vanishing Funk horofunctions and completion of the proof}

\begin{definition} 
Given a  horofunction $h = r_p +\psi$ in $\mathcal{H}$,
we say that $h$ is {\em active at} $q\in\partial \Sigma$ if $b_\psi(q)>0$.
The set of all horofunctions active at $q$ is denoted by $\mathcal{A}_q$,
and we set
\[S_q:=\{p : \text{$h = r_p +\psi \in \mathcal{H}$ is active at $q$}\}.
\]
\end{definition}
Let $F_q$ be the smallest face of $C$ containing $S_q$.
If $S_q$ is empty, set $F_q=\{0\}$.
So $F_q$ corresponds to the face generated by the centres of horofunctions
in $\mathcal{H}$ that are active at $q$.
Recall that $F(q)$ denotes the minimal face of $C$ containing $q$.

\begin{lemma}\label{active-domination}
Suppose that $x_n:=f^n(x)$  has an accumulation point $q\in\partial \Sigma$ and $x_{n_i}\to q$. Then for every $h :=r_p+\psi\in\mathcal{A}_q$,
we have that $M(p/x_{n_i})$ is bounded. Moreover,
\begin{equation}\label{Fq-proper}
 F_q\subseteq F(q).
\end{equation}
If $F_q\neq \{0\}$, then there is a constant $\kappa$,
independent of $p\in F_q\cap\closure\Sigma$, such that
\begin{equation} \label{all-Fq-bound}
M(p/x_{n_i}) \le \kappa
\qquad \text{for $p\in F_q\cap \closure\Sigma$ and $i$ sufficiently large}.
\end{equation}
\end{lemma}

\begin{proof}
Let  $h =r_p+\psi$ be in $\mathcal{A}_q$.
By Proposition~\ref{connected}, $h(x_{n+1})\leq h(x_n)$ for all $n\geq 0$.
Applying this repeatedly and using (\ref{b1}) give
\[
M(p/x_{n_i}) \, b_\psi(x_{n_i}) \le M(p/u) e^{h(x)},
\]
where $x$ is the initial point of the orbit.
Furthermore, $b_\psi(x_{n_i})\to b_\psi(q)>0$ and,
by Corollary~\ref{cor1}, $b_\psi(p)=0$;
hence there exists $C_0<\infty$ such that
\begin{equation} \label{eq:active-order}
p\leq C_0x_{n_i}
\qquad \text{for all $i$ sufficiently large}.
\end{equation}
Passing to the limit yields $p\leq C_0q$, and so $p\in F(q)$.
This proves \eqref{Fq-proper}.

\color{black}
To prove the final assertion, assume that $F_q\neq\{0\}$.
By Lemma~\ref{convex}, we may find $p_1,\ldots,p_r\in S_q$ generating $F_q$,
and we put $s:=p_1+\cdots+p_r$.
Then $s\in\relint F_q$. Adding the finitely many inequalities
\eqref{eq:active-order}, we obtain a constant $C_1<\infty$ such that 
\[
 s\leq C_1 x_{n_i}
\qquad \text{for all $i$ sufficiently large}.
\]
Uniform domination \eqref{eq:uniform-face-domination} supplies a constant
$C_2>0$ with $p\leq C_2s\leq C_1C_2x_{n_i}$
for every $p\in F_q\cap\closure\Sigma$ and all sufficiently large $i$,
proving \eqref{all-Fq-bound}.
\end{proof}

\begin{remark}
As $q$ is a boundary point, $F(q)$ is a proper face of $C$. Thus, (\ref{Fq-proper}) shows that the auxiliary face $F_q$ cannot be the
whole cone. 
\end{remark}

\begin{lemma} \label{-infty} 
Suppose that $\tau =0$ and that every element of $\mathcal{H}$
is bounded below on $\mathcal{O}(f;x)$.
Then, $b_\psi(f^n(x))\to 0$ for all $h=r_p+\psi$ in $\mathcal{H}$.
\end{lemma}

\begin{proof}
Let $q\in\partial \Sigma$ be an accumulation point of $\mathcal{O}(f;x)$
and assume that $x_{n_j}=f^{n_j}(x)\to q$.
Let $\mathcal{A}_q$ and $F_q$ be as in the previous lemma.
Set 
\[
\mathcal{B}_q:=\{h=r_p+\psi\in \mathcal{H}: p\in F_q\}.
\]
By the definition of $F_q$, we have $\mathcal{A}_q\subseteq \mathcal{B}_q$. 

To establish the reverse inclusion,
take $h=r_p+\psi\in\mathcal{B}_q$. Suppose, by way of contradiction, that
$b_\psi(q)=0$. So, $b_\psi(x_{n_j})\to b_\psi(q)=0$.
However, Lemma \ref{active-domination} says that $M(p/x_{n_j})$ is bounded,
hence 
\[
M(p/x_{n_j}) \, b_\psi(x_{n_j})\to 0.
\]
It now follows from (\ref{b1}) that $h(x_{n_j})\to -\infty$, which violates the assumption that $h$ is bounded below on the whole of $\mathcal{O}(f;x)$. Therefore, $b_\psi(q)>0$ and $h\in\mathcal{A}_q$. This shows that $\mathcal{A}_q=\mathcal{B}_q$.

We know that if $h_i = r_{p_i}+\psi_i$ converges to a limit $h = r_p+\psi$
in $\ol{\Sigma}^{d}$, then $\psi_i\to \psi$ in $ \ol{\Sigma}^{F}$
and $p_i\to p$ by Corollary \ref{Walsh2}.
So it follows from Lemma \ref{bpsi} that the map $h=r_p+\psi \mapsto b_\psi$
is continuous, and hence $\mathcal{A}_q$ is open in $\mathcal{H}$. On the other hand, $\mathcal{B}_q$ is closed,  as $F_q$ is closed and  the map $h=r_p+\psi\mapsto p$ is continuous. 

Thus $\mathcal{A}_q$ is both open and closed in the connected space
$\mathcal{H}$. Lemma \ref{lem:inactive} supplies an $h=r_p+\psi\in\mathcal{H}$
with $b_\psi(q)=0$, so $\mathcal{A}_q\neq\mathcal{H}$.
Connectedness therefore implies that 
$\mathcal{A}_q = \emptyset$.

We have shown that $b_\psi(q)=0$ for all accumulation points $q$
of $\mathcal{O}(f;x)$ and $h =r_p+\psi$ in $\mathcal{H}$.
Let $l$ be any subsequential limit of $b_\psi (f^{n}(x))$.
By passing to a further subsequence, we can assume that $f^{n_i}(x)$ converges
to some point $q \in \partial \Sigma$.
Therefore, $l = b_\psi(q) = 0$.
The conclusion follows.
\end{proof}

Combining the results so far, it is now straightforward to complete the proof. 

\begin{proof}[The proof of Conjecture \ref{KN}]
The positive escape rate case, $\tau>0$, was proved by Karlsson \cite{Khb};
see Theorem \ref{Karlsson}. So, suppose that $\tau=0$.

If some $h\in\mathcal{H}$ is unbounded below on $\mathcal{O}(f;x)$,
then the result follows from Lemma~\ref{Vanish1}.

Otherwise, every element of $\mathcal{H}$ is bounded below
on $\mathcal{O}(f;x)$, and Lemma \ref{-infty} gives $b_\psi(f^n(x))\to 0$
for all $h =r_p+\psi$ in $\mathcal{H}$.
Such an $h$ exists by Proposition \ref{connected}.
Applying Lemma \ref{bto0} shows that the result holds in this case also.
\end{proof}

\bibliographystyle{plain}
\bibliography{HilbertDW.bib}

\end{document}